\documentclass{amsart}

\usepackage[normalem]{ulem}

\usepackage{lineno}

\usepackage{soul}

\usepackage{graphicx}

\usepackage{amssymb, amsmath, amsthm, hyperref, euscript, color}
\usepackage[dvipsnames]{xcolor}

\usepackage{amscd}

\usepackage{bbm}

\usepackage{enumitem}

\usepackage[english]{babel}

\numberwithin{equation}{section}

\theoremstyle{plain}

\newtheorem{theorem}{Theorem}

\newtheorem{corollary}[theorem]{Corollary}

\newtheorem{proposition}[theorem]{Proposition}

\newtheorem{remark}[theorem]{Remark}

\newtheorem{lemma}[theorem]{Lemma}

\newtheorem{thm}{Theorem}

\theoremstyle{definition}

\newcommand{\Q}{\mathbb{Q}}

\newcommand{\CP}{{\mathbb C\mkern-0.5mu\mathrm P}}

\newcommand{\QS}{{\mathbb Q\mkern-0.5mu\mathrm S}}

\newcommand{\Z}{\mathbb{Z}}

\newcommand{\Aut}{\textnormal{Aut}}

\newcommand{\id}{\textnormal{id}}

\DeclareMathOperator{\Ks}{KS}

\newcommand{\cs}{\mathbin{\#}}

\makeatletter
\@namedef{subjclassname@2020}{%
  \textup{2020} Mathematics Subject Classification}
\makeatother

\begin{document}

\author{Rafael Torres}

\title[TOP isotopy classes of locally flat simple 2-spheres in $S^2\times S^2$.]{Locally flat simple spheres in $S^2\times S^2$.}

\address{Scuola Internazionale Superiori di Studi Avanzati (SISSA)\\ Via Bonomea 265\\34136\\Trieste\\Italy}

\email{rtorres@sissa.it}


\maketitle

\emph{Abstract}: The paper contains the classification up to ambient isotopy of locally flat embedded simple 2-spheres in $S^2\times S^2$ with non-trivial finite cyclic 2-knot group as well as in small simply-connected ambient 4-manifolds with $b_2 - |\sigma| = 2$.

\section{Introduction.}\label{Introduction}

Let $X$ be a closed oriented topological simply-connected 4-manifold that contains a locally flat embedded simple 2-sphere $S\subset X$. We assume in the sequel that the 2-knot group $\pi_1(X\setminus \nu(S))$ of the exterior $X\setminus \nu(S)$ is a finite cyclic group $\Z/|p|\Z$. This is equivalent to $[S] = p\cdot \gamma\in H_2(X; \Z)$ for some primitive homology class $\gamma$, and $p\in \Z - \{0, \pm 1\}$ is known as the divisibility of $[S]$. Two simple 2-spheres $S_0$ and $S_1$ are said to be equivalent if there is an orientation-preserving homeomorphism of pairs\begin{equation*}(X, S_0)\rightarrow (X, S_1).\end{equation*}If such homeomorphism is isotopic to the identity, we say that $S_0$ and $S_1$ are ambiently isotopic.; see Conway's lectures \cite{[Conway2]} and the bibliography there for further background on this topic.

Boyer \cite[Theorem F]{[Boyer]} classified locally flat simple 2-spheres in $X$ with simply connected exterior up to ambient isotopy. The case of $S^2\times S^2$ as ambient manifold and simply connected exterior was worked out by Sato \cite{[Sato1], [Sato2]}. Lee-Wilczy\'nski \cite{[LeeWilczynski1], [LeeWilczynski2]} and Hambleton-Kreck \cite[Theorem 4.5]{[HambletonKreck3]} determined conditions for the existence of locally flat simple 2-spheres with finite cyclic 2-knot group as well as their uniqueness up to ambient isotopy under the extra assumptions\begin{center}$b_2(X) > 6$ or $b_2(X) > |\sigma(X)| + 2$\end{center}as well as in several cases with $3\leq b_2(X)\leq 6$ \cite[Addendum 1]{[LeeWilczynski2]}.  Conway-Orson \cite{[ConwayOrson]} settled the case of the complex projective plane $\CP^2$ as an ambient 4-manifold. In this paper, we settle several of the missing cases in the literature. Our first main result covers the case of $S^2\times S^2$.
 
\begin{thm}\label{Theorem A}Any two locally flat embedded simple 2-spheres $S_0, S_1\subset S^2\times S^2$ with homology class $[S_0] = [S_1]\in H_2(S^2\times S^2)$ of divisibility $|p|\geq 2$ are ambient isotopic.\end{thm}

Our second main result settles missing cases that are also outside the range of the results of Lee-Wilczy\'nski and those of Hambleton-Kreck.

\begin{thm}\label{Theorem B}Let $X$ be a closed oriented topological simply-connected 4-manifold with non-zero signature that satisfies $b_2(X) = |\sigma(X)| + 2 = 5$ or 6. Any two locally flat embedded simple 2-spheres $S_0, S_1\subset X$ with homology class $[S_0] = [S_1]\in H_2(X)$ of divisibility $|p|\geq 2$ are ambient isotopic.
\end{thm}

The key observation behind our proofs of these results is that a well-known cut-and-paste operation enables the usage of classification results of topological 4-manifolds up to homeomorphism due to Hambleton-Kreck \cite{[HambletonKreck1], [HambletonKreck2], [HambletonKreck3]} to classify locally flat embedded simple 2-spheres up to equivalence through results of Lee-Wilczy\'nski \cite{[LeeWilczynski1], [LeeWilczynski2]}. The strategy is summarized in five steps.\begin{enumerate}
\item Start with an auxiliary closed oriented topological 4-manifold $Y$ with finite cyclic fundamental group  
\item Surgery along a locally flat simple loop $\alpha_Y\subset Y$ provides us with a closed oriented topological simply-connected 4-manifold $X$ and a locally flat embedded simple 2-sphere $S\subset X$ with the trait that\begin{center}$Y\setminus \nu(\alpha_Y) = X\setminus \nu(S)$,\end{center}which realizes a given homology class in $H_2(X)$ and with 2-knot group $\pi_1(Y) = \pi_1(X\setminus \nu(S))$. Employ a result of Tristam \cite{[Tristam]} and Lee-Wilczy\'nski \cite{[LeeWilczynski1], [LeeWilczynski2]} to guarantee that all possible homology classes are indeed realized in this way.
\item Due to the local nature of the surgery in Step (2), classification results of Hambleton-Kreck that determine the homeomorphism class of $Y$ are used to apply a result of Lee-Wilczy\'nski \cite{[LeeWilczynski1], [LeeWilczynski2]} to determine the equivalence class of the simple 2-sphere $S\subset X$.
\item Up to composition with a self-homeomorphism of $X$, the homeomorphism of pairs in Step (3) induces the identity map on the second homology group $H_2(X)$. This step uses the structure of $\Aut(H_2(X), Q_X)$ as analyzed by Wall \cite{[Wall]}
\item The equivalence of the simple 2-spheres is then upgraded to ambient isotopy by results of Perron \cite{[Perron]} and Quinn \cite{[Quinn2]}.
\end{enumerate}

The principal auxiliary 4-manifolds of Step (1) in this paper are $\Q$-homology 4-spheres with finite cyclic fundamental group, and we briefly describe them and their basic topological invariants in Section \ref{Section Auxiliary Manifolds}. The surgical procedure of Step (2) and its properties are described in Section \ref{Section Surgery}. Section \ref{Section Target Classes} contains a foundational realization result due to Lee-Wilczy\'nski \cite{[LeeWilczynski1], [LeeWilczynski2]} and Hambleton-Kreck \cite[Theorem 4.5]{[HambletonKreck1]} that is used in Step (3), and the list of homology classes that pertain to Theorem \ref{Theorem A} are stated explicitly. Explicit constructions of the locally flat simple 2-spheres in $S^2\times S^2$ are given in Section \ref{Section Spheres in S2xS2}. The simple 2-spheres are determined up to equivalence in Section \ref{Section Homeomorphism of Pairs}. Section \ref{Section Proofs} contains the proofs of Theorem \ref{Theorem A} and Theorem \ref{Theorem B}. The tools and method used in this paper also cover the cases of locally flat simple 2-spheres of self-intersection zero in $\CP^2\#\overline{\CP^2}$ and $\ast\CP^2\#\overline{\CP^2}$, where $\ast \CP^2$ is the Chern manifold \cite[Theorem 1.8]{[Freedman]}. 

\smallskip
\smallskip
{\bf{Acknowledgements:}} We thank Daniel Kasprowski and Anthony Conway for useful e-mail exchanges and for their input on a previous version of this note. Las tuber\'ias fueron hechas por Alejandra Foggia. Del tega dela je nastal na Tolminu in zahvaljujemo se ekipi PRH2026 za njihovo \u{c}udovito gostoljubje.

\smallskip
\smallskip
{\bf{Disclosure of no AI use:}} No AI tool was used in the production of this note. 

\section{Homology representatives, $\QS^4$s, surgery and homeomorphisms of 2-knot exteriors.}\label{Section Technology}

\subsection{Representatives of homology classes of a given divisibility}\label{Section Target Classes}As it was mentioned in the Introduction, Lee-Wilczy\'nski \cite{[LeeWilczynski1], [LeeWilczynski2]} and Hambleton-Kreck \cite[Theorem 4.5]{[HambletonKreck3]} determined necessary and sufficient conditions for a non-zero homology class to be represented by a locally flat embedded sphere.

\begin{theorem}\label{Theorem LWHK}Lee-Wilczy\'nski, Hambleton-Kreck. Let $X$ be a closed oriented topological simply-connected 4-manifold. A homology class $\alpha\in H_2(X;\Z)$ of nonzero divisibility $p$ is represented by a locally flat embedded simple 2-sphere $S\subset X$ if and only if\begin{equation*}
b_2(X)\geq \underset{0\leq j < p}{\max}\Big|\sigma(X) - \frac{2j(p - j)}{p^2}\alpha\cdot \alpha\Big| 
\end{equation*}and\begin{equation*}\Ks(X) = \frac{1}{8}(\sigma(X) - \alpha\cdot \alpha) \mod 2\end{equation*}if $\alpha$ is characteristic.\end{theorem}

The second identity of Theorem \ref{Theorem LWHK} is related to work of Kervaire-Milnor \cite{[KervaireMilnor]}. For the remaining part of this section, we flesh out the cases that must be considered to prove our results. We first consider the case of $S^2\times S^2$ as an ambient 4-manifold. Sato \cite{[Sato1], [Sato2]} showed that locally flat simple 2-spheres in $S^2\times S^2$ that represent the same primitive homology class are unique up to ambient isotopy. Therefore, we consider the cases of homology classes of divisibility different to $\pm 1$.

\begin{corollary}\label{Corollary Classes S2xS2}Let $x = [S^2\times \{pt\}]$ and $y = [\{pt\}\times S^2]$ be the standard generators of the group $H_2(S^2\times S^2) = \Z\times \Z$. A homology class $\alpha = a\cdot x+b\cdot y\in H_2(S^2\times S^2)$ of divisibility $|p|\neq 1$ is represented by a locally flat embedded simple 2-sphere in $S^2\times S^2$ if and only if either\begin{enumerate}
\item $a = p$ and $b = 0$ or
\item $a = 0$ and $b = p$.\end{enumerate}\end{corollary}

\begin{proof}A result of Tristam \cite[Theorem 4.5]{[Tristam]} states that a class $\alpha = a\cdot x + b\cdot y$ is not represented by a locally flat embedded simple 2-sphere in $S^2\times S^2$ if $gcd(a, b) > 1$ and both $a$ and $b$ are non-zero integers. Theorem \ref{Theorem LWHK} states that the classes $p\cdot x$ and $p\cdot y$ are represented by locally flat simple 2-spheres in $S^2\times S^2$.\end{proof}

The next corollary concerns the case of the non-trivial $S^2$-bundle over $S^2$. 

\begin{corollary}\label{Corollary Classes Twisted}Let $x$ and $y$ be generators of the group $H_2(\CP^2\cs \overline{\CP^2}) = \Z\times \Z$ such that $x^2 = 1 = - y^2$ and $x\cdot y = 0$. A homology class $\alpha = a\cdot x + b\cdot y\in H_2(\CP^2\cs \overline{\CP^2})$ of divisibility $|p|\geq 2$ is represented by a locally flat embedded simple 2-sphere in $\CP^2\cs \overline{\CP^2}$ if and only if one of the following holds\begin{enumerate}\item $|a| = |p| = |b|$,
\item $a \in \{0, \pm 2\}$ and $b = 0$ or
\item $|b| = 2$ and $a = 0$.
\end{enumerate}\end{corollary}

\begin{proof}The corollary follows from a straight-forward application of Theorem \ref{Theorem LWHK} given that $b_2(\CP^2\cs\overline{\CP^2}) = 2$.\end{proof}

Finally, we record the realizability result corresponding to the non-smoothable homotopy $\CP^2\#\overline{\CP^2}$. 

\begin{corollary}\label{Corollary Classes KS}Let $x$ and $y$ be generators of the group $H_2(\ast\CP^2\cs \overline{\CP^2}) = \Z\times \Z$ such that $x^2 = 1 = - y^2$ and $x\cdot y = 0$. A homology class $\alpha = a\cdot x + b\cdot y\in H_2(\ast \CP^2\cs \overline{\CP^2})$ of divisibility $|p|\geq 2$ is represented by a locally flat embedded simple 2-sphere in $\ast\CP^2\cs \overline{\CP^2}$ if and only if one of the following holds\begin{enumerate}\item $|a| = |p| = |b|$ and $p = 0 \mod 2$,
\item $a \in \{0, \pm 2\}$ and $b = 0$ or
\item $|b| = 2$ and $a = 0$.
\end{enumerate}\end{corollary}

\begin{proof}The corollary follows from Theorem \ref{Theorem LWHK}. The characteristic elements are $(a, b)\in \Z\times \Z$ such that $a\neq 0 \mod 2$ and $b\neq 0 \mod 2$. The corresponding homology classes are excluded by the second equality of Theorem \ref{Theorem LWHK} since $\Ks(\ast\CP^2\cs\overline{\CP^2}) = 1$. This explains the difference between Item (1) of Corollary \ref{Corollary Classes KS} and Item (1) of Corollary \ref{Corollary Classes Twisted}.\end{proof}


\subsection{Surgery and belt 2-spheres}\label{Section Surgery}Given an auxiliary 4-manifold $Y$, we now consider a classical cut-and-paste procedure \cite{[CappellShaneson], [Gordon], [Hillman], [Sato3]} that provides us with\begin{enumerate}
\item an ambient 4-manifold $X_\epsilon$,
\item a locally flat simple 2-sphere $S\subset X_\epsilon$ and
\item an obstruction for the existence of a locally flat simple 2-sphere that is equivalent to $S$.
\end{enumerate}For the purposes of this note, the auxiliary 4-manifold $Y$ will be a closed oriented topological 4-manifold with finite cyclic fundamental group of order $|p|\geq 2$. A framed simple loop $\alpha_Y\subset Y$ is to be assumed to generate $\pi_1(Y) = \Z/|p|\Z$. Denote its tubular neighborhood by $\nu(\alpha_Y)\subset Y$ and let $\epsilon:\nu(\alpha_Y)\rightarrow S^1\times D^3$ be the framing \cite[\S 4.1]{[GompfStipsicz]}; see \cite[\S 9]{[FreedmanQuinn]}, \cite[Chapter 5]{[FNOP]} for the existence and uniqueness results of such a compact 4-manifold. The closed oriented topological 4-manifold\begin{equation}\label{Loop Surgery}X_\epsilon:= (Y\setminus \overset{\circ}{\nu}(\alpha_Y))\cup_\epsilon (D^2\times S^2)\end{equation}has trivial fundamental group by the Seifert-van Kampen theorem: this will be our ambient manifold. There are two choices of framings to be considered \cite{[Gluck]}, and we encode the choice by abusing notation and setting $\epsilon\in \{0, 1\}$. In particular, the choice $\epsilon = 0$ corresponds to the trivial framing, i.e., the framing that extends to a self-homeomorphism of $D^2\times S^2$. The following lemma summarizes several properties of the construction (\ref{Loop Surgery}) that are useful for our purposes.

\begin{lemma}\label{Lemma Properties Belt}The belt 2-sphere $S:= \{0\}\times S^2\subset D^2\times S^2$ of the surgery (\ref{Loop Surgery}) is a locally flat embedded simple 2-sphere in $X_\epsilon$ with exterior\begin{equation}\label{Local Nature}X_\epsilon\setminus \overset{\circ}{\nu}(S) = Y\setminus \overset{\circ}{\nu}(\alpha_Y)\end{equation}and 2-knot group\begin{equation}\pi_1(X_\epsilon\setminus \overset{\circ}{\nu}(S)) = \pi_1(Y\setminus \overset{\circ}{\nu}(\alpha_X)) = \pi_1(Y)\end{equation}for $\epsilon \in \{0, 1\}$. Its homology class has divisibility $p$ and $[S]^ 2 = 0$.

The Euler characteristic, signature and Kirby-Siebenmann invariants of the two 4-manifolds involved in (\ref{Loop Surgery}) satisfy\begin{enumerate}
\item $\chi(X_\epsilon) = \chi(Y) + 2$,

\item $\sigma(X_\epsilon) = \sigma(Y)$ and

\item $\Ks(X_\epsilon) = \Ks(Y)$.
\end{enumerate}\end{lemma}The proof of Lemma \ref{Lemma Properties Belt} is straight-forward, and the details are left to the interested reader; see \cite[Theorem 9.2]{[FNOP]} for the related gluing properties of the Kirby-Siebenmann invariant.

The construction (\ref{Loop Surgery}) can be reversed by doing surgery along the belt 2-sphere $S\subset X_\epsilon$ and putting together\begin{equation}\label{Sphere Surgery}Y = (X_\epsilon\setminus \overset{\circ}{\nu}(S))\cup (S^1\times D^3).\end{equation}The 4-manifold $Y$ in (\ref{Sphere Surgery}) is well-defined since any self-homeomorphism of the boundary $\partial(X_\epsilon\setminus \overset{\circ}{\nu}(S)) = S^1\times S^2$ extends to a self-homeomorphism of $S^1\times D^3$ by a result of Laudenbach-Po\'enaru \cite{[LP]}. The core loop $\alpha_Y:=S^1\times \{0\}\subset S^1\times D^3\subset Y$ in the construction (\ref{Local Nature}) is well-defined up to isotopy by the conjugacy class of a meridian $\mu_S$ of the simple 2-sphere $S$ in $\pi_1(X_\epsilon\setminus \overset{\circ}{\nu}(S)) = \pi_1(Y)$ \cite{[Sato3]}. Notice that away from the seam of the gluings (\ref{Loop Surgery}) and (\ref{Sphere Surgery}), the compact 4-manifolds with boundary $S^1\times S^2$ involved are the same in the sense that (\ref{Local Nature}) holds. This observation along with work of Hambleton-Kreck and Lee-Wilczi\'nski will be used in Section \ref{Section Homeomorphism of Pairs} to determine up to equivalence any two locally flat simple 2-spheres of a given divisibility under certain conditions.

\begin{figure}
    \centering
    \includegraphics[width=0.9\linewidth]{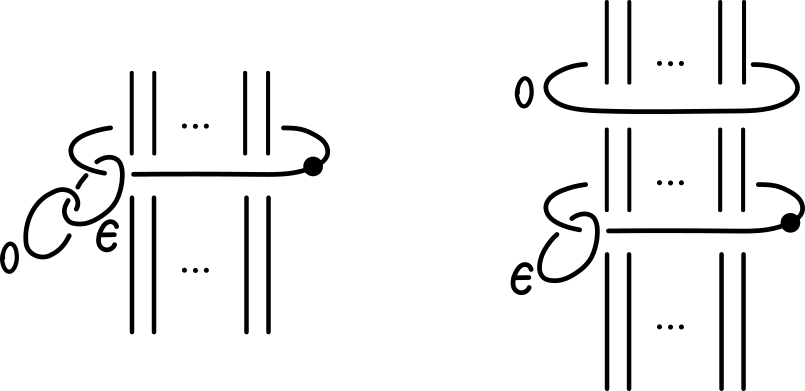}
    \caption{Surgery depicted}
    \label{fig:placeholder}
\end{figure}

\begin{figure}
    \centering
    \includegraphics[width=0.4\linewidth]{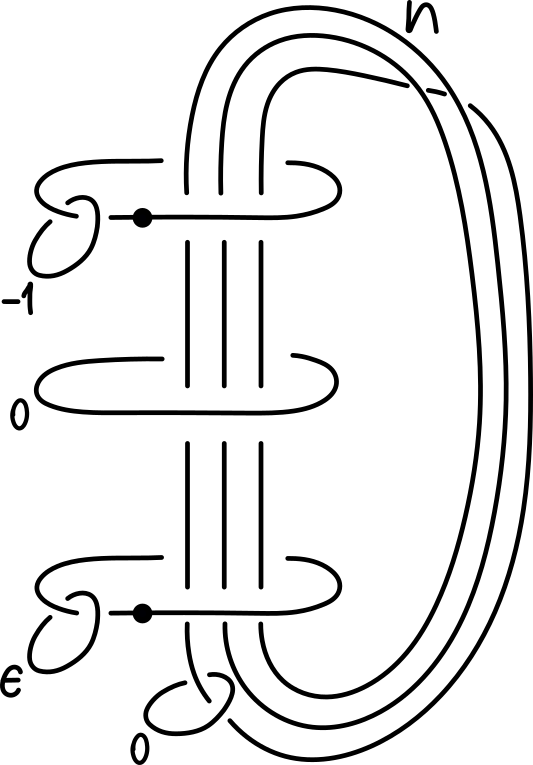}
    \caption{$\Q$-homology 4-sphere, framing and surgery}
    \label{fig:placeholder}
\end{figure}

In the presence of a smooth structure on the auxiliary 4-manifold $Y$, its handlebody can be employed to  describe a handlebody of $X_\epsilon$ that makes the belt 2-sphere explicit as follows. By ignoring the 0-framed and the $\epsilon$-framed 2-handles on the lefthand side of Figure 1, we obtain a portion of a handlebody of $Y$, where the 1-handle (dotted circle) corresponds to $\alpha_Y\subset Y$. Adding this pair of 2-handles corresponds to performing the surgery (\ref{Loop Surgery}) \cite[Figure 5]{[Akbulut]}. In particular, the lefthand side of Figure 1 is a portion of the handlebody of $X_\epsilon$ that depicts the seam of the surgery. Slide the 0-framed 2-handle under the 1-handle to obtain the handlebody on the righthand side of Figure 1. This is the handlebody of $X_\epsilon$ and the 0-framed 2-handle parallel to the dotted circle is the tubular neighborhood of the belt 2-sphere $S\subset X_\epsilon$. The process of doing surgery on this 2-sphere as in (\ref{Sphere Surgery}) is depicted by turning this 0-framed 2-handle into a dotted circle. Call this 1-handle $h_1$. Sliding the 1-handle that links the $\epsilon$-framed 2-handle over $h_1$ recovers the handlebody of $Y$ for either value of $\epsilon$.

The local nature of the surgical operations (\ref{Loop Surgery}) and (\ref{Sphere Surgery}) provides an immediate obstruction to study equivalence classes of locally flat simple 2-spheres that we state as the following lemma.

\begin{lemma}\label{Lemma Construction Obstruction}Let $S_0, S_1\subset X$ be locally flat embedded simple 2-spheres with trivial tubular neighborhood, where $X$ is a closed oriented topological simply-connected 4-manifold. Suppose that there is a homeomorphism of pairs\begin{equation}\label{Homeo Obstruction}F:(X, S_0)\rightarrow (X, S_1).\end{equation}There is a homeomorphism of pairs\begin{equation}\label{Homeo Obstruction 2}f:(Y, \alpha_Y)\rightarrow (Y', \alpha_{Y'})\end{equation}for\begin{center}$Y:= (X\setminus \overset{\circ}{\nu}(S_0))\cup(S^1\times D^3)$ and $Y:= (X\setminus \overset{\circ}{\nu}(S_1))\cup (S^1\times D^3)$,\end{center}and the homotopy classes of the core loops $\alpha_Y\subset Y$ and $\alpha_{Y'}\subset Y'$ generate the groups $\pi_1(Y) \cong \pi_1(Y')$. Moreover, the isomorphism of the fundamental groups induced by (\ref{Homeo Obstruction 2}) sends the conjugacy class of $\alpha_Y$ to the conjugacy class of $\alpha_{Y'}$.\end{lemma}

\begin{proof}We assemble the homeomorphism (\ref{Homeo Obstruction 2}) out of the homeomorphism (\ref{Homeo Obstruction}). The latter yields a homeomorphism $F_0: X\setminus \overset{\circ}{\nu}(S_0)\rightarrow X\setminus \overset{\circ}{\nu}(S_1)$ between the exteriors of the simple 2-spheres. We  get a  diagram\begin{equation}\label{Diagram 1}
\begin{CD}
X\setminus \overset{\circ}{\nu}(S_0) @>F_0>> X\setminus \overset{\circ}{\nu}(S_1)\\
@VV\id_1V            @VV\id_2V\\
Y\setminus \overset{\circ}{\nu}(\alpha_Y)@>f_0>>  Y\setminus \overset{\circ}{\nu}(\alpha_{Y'})
\end{CD}\end{equation}given (\ref{Local Nature}), where the horizontal homeomorphism on the bottom of the diagram is defined by $f_0:= \id_2\circ F_0 \circ (\id_1^{-1})$. Since any self-homeomorphism $S^1\times S^2\rightarrow S^1\times S^2$ extends to a homeomorphism $S^1\times D^3\rightarrow S^1\times D^3$, we obtain (\ref{Homeo Obstruction 2}). The proof of the other claims is straight-forward.\end{proof}

\subsection{Auxiliary 4-manifolds: $\Q$-homology 4-spheres with cyclic $\pi_1$}\label{Section Auxiliary Manifolds}A closed topological 4-manifold $M$ that shares the $\Q$-homology of the 4-sphere is known as a $\Q$-homology 4-sphere. Its Euler characteristic is $\chi(M)  = 2$ and its signature $\sigma(M) = 0$. It is determined up to homeomorphism by its Kirby-Siebenmann invariant $\Ks(M)$ and the second Stiefel-Whitney classes $w_2(M)$ and $w_2(\widetilde{M})$, where $\widetilde{M}$ is its universal cover, by the classification result of Hambleton-Kreck \cite[Theorem C]{[HambletonKreck3]} of closed oriented topological 4-manifolds with finite cyclic fundamental group. The statement of the following proposition is a refinement of \cite[Proposition 4.1]{[HambletonKreck3]} and includes an explicit restriction on the possible fundamental groups of these objects.

\begin{proposition}\label{Proposition QHSpheres}Hambleton-Kreck.\
\begin{enumerate}
\item Up to homeomorphism, there is a unique $\Q$-homology 4-sphere $\Sigma_p$ with\begin{center}$\pi_1(\Sigma_p) = \Z/|p|\Z$, and $w_2(\Sigma_p) = 0 = \Ks(\Sigma_p)$.\end{center}

\item Up to homeomorphism, there is a unique $\Q$-homology 4-sphere $\Sigma_p'$ with\begin{center}$\pi_1(\Sigma'_p) = \Z/|p|\Z$, $w_2(\Sigma_p') \neq 0$ and $\Ks(\Sigma_p') = 0$\end{center}provided the order of the fundamental group satisfies $|p| = 0 \mod 2$. If $|p|\neq 0 \mod 2$, no such 4-manifold exists. Moreover, the second Stiefel-Whitney class of its universal cover $\widetilde{\Sigma'_p}$ is zero.

\item Up to homeomorphism, there is a unique $\Q$-homology 4-sphere $\ast \Sigma_p'$ with\begin{center}$\pi_1(\ast\Sigma'_p) = \Z/|p|\Z$, $w_2(\ast \Sigma_p') 
\neq 0$ and $\Ks(\ast \Sigma_p') = 1$\end{center}provided the order of the fundamental group satisfies $|p| = 0 \mod 2$. If $|p|\neq 0 \mod 2$, no such 4-manifold exists. Moreover, the second Stiefel-Whitney class of its universal cover $\widetilde{\ast\Sigma'_p}$ is zero.
\end{enumerate}
\end{proposition}

\begin{remark}The restriction on the fundamental group in Proposition \ref{Proposition QHSpheres} is not explicitly stated in \cite[Theorem E]{[Torres]}. This result and its proof hold under the hypothesis that the finite cyclic group has even order; see \cite[Section 2.10]{[Torres]}.\end{remark}

We apply the procedure described in Section \ref{Section Surgery} to the $\Q$-homology 4-spheres of Proposition \ref{Proposition QHSpheres} to obtain locally flat embedded simple 2-spheres in ambient 4-manifolds that realize each homeomorphism class of closed oriented topological simply-connected 4-manifolds with Euler characteristic four and signature zero. The corresponding homeomorphism classes of the 4-manifold built in (\ref{Loop Surgery}) in terms of the chosen framing are listed in the following lemma, where we abuse notation and summarize the choice of framing by $\epsilon\in \{0, 1\}$. We specify the order of the fundamental group by specifying $|p| = 2q$ or $2q + 1$ in our notation, accordingly. 

\begin{lemma}\label{Lemma QHSpheres}\

\begin{enumerate} 
\item  If $Y = \Sigma_{2q}$, then $X_\epsilon$ is homeomorphic to $S^2\times S^2$ for $\epsilon\in \{0, 1\}$.

\item If $Y = \Sigma_{2q}'$, then $X_\epsilon$ is homeomorphic to $\CP^2\cs \overline{\CP^2}$ for $\epsilon\in \{0, 1\}$.

\item  If $Y = \Sigma_{2q + 1}$, then $X_0$ is homeomorphic to $S^2\times S^2$.

\item  If $Y = \Sigma_{2q + 1}$, then $X_1$ is homeomorphic to $\CP^2\cs \overline{\CP^2}$.

\item If $Y = \ast \Sigma_{2q}'$, then $X_\epsilon$ is homeomorphic to $\ast\CP^2\cs \overline{\CP^2}$ for $\epsilon \in \{0, 1\}$.\end{enumerate}\end{lemma}

\begin{proof}The 4-manifolds of first four items are smoothable. We describe straight-forward proofs of Items (1) - (4) based on Kirby calculus. Handlebodies for the $\Q$-homology 4-spheres $\Sigma_2$ and $\Sigma_2'$ are drawn in \cite[Figure 5.46]{[GompfStipsicz]} with framing $n = 0$ and $n = 1$, respectively. It is straight-forward to extend their construction to $\Sigma_p$ and $\Sigma_p'$ by wrapping the $n$-framed 2-handle $p$ times about the dotted circle. A handlebody of $\Sigma_3$ is obtained from Figure 2 by ignoring the -1 framed 2-handle, the 1-handle it links, the 0-framed 2-handle that is parallel to the dotted circles and the $\epsilon$-framed 2-handle, and then adding a 3-handle and a 4-handle. If $p \neq 0 \mod 2$, there is a diffeomorphism between $\Sigma_p$ and $\Sigma_p'$; cf. \cite[Theorem V.2]{[Pao]}. To prove that such diffeomorphism exists using Kirby calculus, introduce a cancelling 1- and 2-handle pair, the latter handle with framing -1 to the handlebody of $\Sigma_{2q + 1}$. For simplicity and clarity, the case of $\Sigma_3$ is drawn in Figure 2. Slide the 1-handle from the cancelling pair over the 1-handle of the handlebody of the $\Q$-homology 4-sphere \cite[Figure 5.39]{[GompfStipsicz]}. A handlebody is obtained from Figure 2 by ignoring the 0-framed 2-handle that is parallel to the dotted circles and the $\epsilon$-framed 2-handle. Handleslides of the $n$-framed 2-handle over the -1 framed 2-handle, and then over the 0-framed 2-handle that links the $n$-framed 2-handle show that the framing $n$ can be changed into either $n - 1$ or $n + 1$. Thus, it can taken to be $n = 0, 1$ without altering the diffeomorphism type of the $\Q$-homology 4-sphere. Hence, there is a diffeomorphism $\Sigma_{2q + 1}\rightarrow \Sigma_{2q +1}'$. The key observation is that this property holds provided the $n$-framed 2-handle links an odd number of times the 1-handle that represents the generator of the fundamental group (the exact opposite occurs if the $n$-framed 2-handle links an even number of times the 1-handle).
The proofs of Item (3) and Item (4) are as follows. Again, we consider the case $\Sigma_3$ for the sake of clarity and it is straight-forward to extend the argument for all odd values $2q + 1$. A handlebody of $X_\epsilon$ is drawn in Figure 2: ignore the -1-framed 2-handle and the dotted circle that it links. Without loss of generality, we can set $n = 0$. Handleslides and a handle cancelation reveal that $X_0$ is diffeomorphic to $S^2\times S^2$, while $X_1$ is diffeomorphic to $\CP^2\#\overline{\CP^2}$. In the latter case, the framing of the 2-handle that links the dotted circle changes from 0 to an odd value after the handleslides. Item (1) and Item (2) follow from a similar argument, and the details are left to the reader.

The existence of the homeomorphism of Item (5) follows from the topological invariants listed in Proposition \ref{Proposition QHSpheres}, Lemma \ref{Lemma Properties Belt}, the value of the second Stiefel-Whitney class $w_2(\ast\Sigma_{2q}'\setminus \overset{\circ}{\nu}(\ast\alpha_{2q})) = w_2(\ast\Sigma_{2q}')\neq 0$ and Freedman's classification of closed oriented topological simply-connected 4-manifolds \cite{[Freedman]}, \cite[Theorem 1.2.27]{[GompfStipsicz]}.\end{proof}

The homeomorphisms of Lemma \ref{Lemma QHSpheres} is used to transport the belt 2-sphere in $X_\epsilon$ to a locally flat embedded 2-sphere in $S^2\times S^2$ or $\CP^2\#\overline{\CP^2}$ with zero Euler number.

\subsection{Manufacturing locally flat simple 2-spheres in $S^2\times S^2$ with 2-knot group $\Z/|p|\Z$}\label{Section Spheres in S2xS2}The following proposition delves deeper into several properties of the simple 2-spheres that represent the homology classes listed in Corollary \ref{Corollary Classes S2xS2}

\begin{proposition}\label{Proposition Spheres in S2xS2}For $|p|\geq 2$, the homology classes\begin{center}$p\cdot [S^2\times \{pt\}]$ and $p\cdot [\{pt\}\times S^2]$\end{center}are represented by a locally flat embedded simple 2-sphere $S\subset S^2\times S^2$ with trivial tubular neighborhood and exterior\begin{equation}\label{Desired Exterior}(S^2\times S^2)\setminus \nu(S) = \Sigma_p\setminus \nu(\alpha_p),\end{equation}where $\Sigma_p$ is a $\Q$-homology 4-sphere with $w_2(\Sigma_p) = 0$, and fundamental group $\pi_1(\Sigma_p) = \Z/|p|\Z$ generated by the simple loop $\alpha_p\subset \Sigma_p$.\end{proposition}

Proposition \ref{Proposition Spheres in S2xS2} is an extension of a result of Sato \cite[Lemma 3.1]{[Sato3]} on $\Z$-homology 4-spheres to $\Q$-homology 4-spheres, and their proofs are similar. 

\begin{proof}Pick a $\Q$-homology 4-sphere $\Sigma_p$ with finite cyclic fundamental group of fixed order $|p|\geq 2$ from Proposition \ref{Proposition QHSpheres} and apply to it the procedure described in Section \ref{Section Surgery} to obtain a locally flat embedded simple 2-sphere $S\subset X$. Without loss of generality and guided by Lemma \ref{Lemma QHSpheres}, we can assume that the choice of framing yields a simply connected 4-manifold with $w_2(X) = 0$ and omit the framing from our notation. Lemma \ref{Lemma QHSpheres} yields a homeomorphism\begin{equation}\label{Homeomorphism from Lemma}f:X\rightarrow S^2\times S^2,\end{equation}the image of the belt 2-sphere $f(S)\subset S^2\times S^2$ is a locally flat embedded simple 2-sphere and we denote it by $S$. Its exterior is (\ref{Desired Exterior}) and its homology class is of divisibility $|p|$ by Lemma \ref{Lemma Properties Belt}. To see that $S$ does represent the desired homology class, we use an argument due to Sato \cite[Proof of Lemma 3.1]{[Sato3]}. For a given basis $\{x, y\}$ of the second homology group, the class of the simple 2-sphere $S\subset S^2\times S^2$ corresponds to the element $p\cdot y\in H_2(S^2\times S^2) = \Z\times \Z$; cf. \cite[Proposition 4.1]{[Sato3]}. The homomorphism of homology groups $f_\ast: H_2(X)\rightarrow H_2(S^2\times S^2)$ induced by (\ref{Homeomorphism from Lemma} is an element of the group\begin{equation}\label{Automorphisms S2xS2}\Aut(\Z\times \Z, \begin{pmatrix}
0 & 1 \\
1 & 0 
\end{pmatrix}) = \Big\{\pm\begin{pmatrix}
0 & 1 \\
1 & 0 
\end{pmatrix},\pm \begin{pmatrix}
1 & 0 \\
0 & 1 
\end{pmatrix}\Big\}\end{equation}determined in \cite{[Quinn2]} with generators listed by Wall \cite{[Wall]}. After employing an element of this group and changing orientation of $S^2\times S^2$ and/or the generators of $H_2(S^2\times S^2)$ if needed, we conclude that $S$ represents the desired homology class. Since the choice of $p$ was arbitrary, Proposition \ref{Proposition Spheres in S2xS2} follows.\end{proof}

\begin{remark}\label{Remark Construction Sato}Sato gives a construction of locally flat simple 2-spheres $S_F\subset S^2\times S^2$ from a given 2-sphere $F\subset S^4$ in the 4-sphere in \cite[p. 484]{[Sato1]}, \cite[Example 3.2]{[Sato3]}. Denote by $\mu_F$ a meridian of $F$ and let $\gamma\subset S^4$ be a simple loop that is disjoint from $F$. The loop is well-defined up to isotopy \cite[Example 4.1.3]{[GompfStipsicz]} and there is a homeomorphism $S^4\setminus \nu(\gamma)\rightarrow D^2\times S^2$. In particular, $F \subset D^2\times S^2\subset S^4$. Doing surgery as in (\ref{Loop Surgery}) along $\gamma$ yields a locally flat 2-sphere $S_F$ in the double\begin{equation}\label{Gluing Sato}S^2\times S^2 = (D^2\times S^2) \cup (D^2\times S^2).\end{equation}The 2-knot group of $S_F\subset S^2\times S^2$ is isomorphic to\begin{equation*}\pi_1(S^2\times S^2\setminus \nu(S_F))\cong \pi_1(S^4\setminus \nu(F))/N,\end{equation*}where $N$ is the normal closure generated by the homotopy class $[\gamma]\in \pi_1(S^4\setminus \nu(F))$. Moreover, if $[\gamma] = [\mu_F]\in H_1(S^4\setminus \nu(\mu_F))$, then $S_F\subset S^2\times S^2$ represents the generator of $H_2(S^4\setminus \nu(\gamma))$. In particular, if the simple loop $\gamma$ is homologous in $S^4\setminus \nu(\gamma)$ to a loop that winds $p$ times about $\mu_F$, then $S_F$ realizes the homology class $p\cdot [S^2\times \{pt\}]\in H_2(S^2\times S^2)$ after possible changes of orientation of $S_F$ and/or $S^2\times S`2$. A self-homeomorphism of $S^2\times S^2$ can be used to represent the class $p\cdot [\{pt\}\times S^2]$. Choosing $F\subset S^4$ to be the unknotted 2-sphere, then $S_F\subset S^2\times S^2$ represents $p[S^2\times \{pt\}]$ or $p[\{pt\}\times S^2]$ in $H_2(S^2\times S^2)$ and its 2-knot group is $\pi_1(S^2\times S^2\setminus \nu(S_F)) = \Z/|p|\Z$ as in Proposition \ref{Proposition Spheres in S2xS2}.\end{remark}

\subsection{Manufacturing locally flat simple 2-spheres in $\CP^2\cs \overline{\CP^2}$ with 2-knot group $\Z/|p|\Z$}\label{Section Spheres in Twisted}We now consider the task of Section \ref{Section Spheres in S2xS2} when the ambient 4-manifold is the nontrivial 2-sphere bundle over the 2-sphere. The following proposition addresses several properties of the simple 2-spheres that represent the homology classes listed in Corollary \ref{Corollary Classes Twisted} with Euler number zero. We follow the notation of Corollary \ref{Corollary Classes Twisted} regarding the generators $x$ and $y$ of $H_2(\CP^2\cs \overline{\CP^2}) = \Z\times \Z$ in this section.

\begin{proposition}\label{Proposition Spheres in Twisted}Let $|p|\geq 2$ and $|a| = |b| = |p|$. Suppose with $p = 0 \mod 2$. The homology classes $a\cdot x + b\cdot y\in H_2(\CP^2\cs \overline{\CP^2})$ are represented by a locally flat embedded simple 2-sphere $S\subset \CP^2\cs \overline{\CP^2}$ with trivial tubular neighborhood and exterior\begin{equation*}(\CP^2\cs \overline{\CP^2})\setminus \nu(S) = \Sigma'_p\setminus \nu(\alpha_p'),\end{equation*}where $\Sigma_p'$ is a smoothable $\Q$-homology 4-sphere with $w_2(\Sigma_p) \neq 0$ and fundamental group $\pi_1(\Sigma_p) = \Z/|p|\Z$ generated by the loop $\alpha_p'\subset \Sigma_p'$.

If $p \neq 0 \mod 2$, the homology classes $a\cdot x + b\cdot y\in H_2(\CP^2\cs \overline{\CP^2})$ are represented by a locally flat embedded simple 2-sphere $S\subset \CP^2\cs \overline{\CP^2}$ with exterior\begin{equation*}(\CP^2\cs \overline{\CP^2})\setminus \nu(S) = \Sigma_p\setminus \nu(\alpha_p),\end{equation*}where $\Sigma_p$ is a $\Q$-homology 4-sphere with $w_2(\Sigma_p) = 0$, and fundamental group $\pi_1(\Sigma_p) = \Z/|p|\Z$ generated by the loop $\alpha_p\subset \Sigma_p$.\end{proposition}

Small changes to the proof of Proposition \ref{Proposition Spheres in S2xS2} yields a proof of Proposition \ref{Proposition Spheres in Twisted} and the details are left to the interested reader. We finish this section by describing how locally flat simple 2-spheres in the 4-sphere can be employed  to produce locally flat simple 2-spheres as in Proposition \ref{Proposition Spheres in Twisted} through a tweak of Sato's construction discussed in Remark \ref{Remark Construction Sato}.

\begin{remark}\label{Remark Construction Sato 2}A change of the gluing diffeomorphism in (\ref{Gluing Sato}) yields a locally flat 2-sphere $S_F\subset \CP^2\#\overline{\CP^2}$ with $[S_F]^2 = 0$ from a given locally flat 2-sphere $F\subset S^4$ as described in Remark \ref{Remark Construction Sato}. The connected sum $\CP^2\#\overline{\CP^2}$ is homeomorphic to the non-trivial 2-sphere bundle over the 2-sphere\begin{equation}\label{Gluing Sato 1}S^2\widetilde{\times} S^2 = (D^2\times S^2) \cup_{\varphi_\theta} (D^2\times S^2),\end{equation}where the gluing diffeomorphism in (\ref{Gluing Sato 1}) is not isotopic to (\ref{Gluing Sato}) \cite{[Gluck]}. The induced isomorphism sends a homology class $\alpha = a\cdot x + b\cdot y$ to $\zeta = (a - b)\cdot w + b\cdot z$, where $w$ and $z$ are represented by the section and fiber in (\ref{Gluing Sato 1}), respectively. 
\end{remark}



\subsection{Manufacturing locally flat simple 2-spheres in $\ast \CP^2\cs \overline{\CP^2}$ with 2-knot group $\Z/|p|\Z$}\label{Section Spheres in KS}We now consider the same task of the previous two sections in the stated non-smoothable ambient 4-manifold for simple 2-spheres of Euler number zero. We follow the notation of Corollary \ref{Corollary Classes KS} regarding the generators $x$ and $y$ of the second homology group $H_2(\ast\CP^2\cs \overline{\CP^2}) = \Z\times \Z$ in this section.

\begin{proposition}\label{Proposition Spheres in KS}The homology classes $a\cdot x + b\cdot y\in H_2(\ast \CP^2\cs \overline{\CP^2})$ that satisfy $|a| = |b| = |p|\geq 2$ and $p = 0 \mod 2$ are represented by a locally flat embedded simple 2-sphere $S\subset \ast \CP^2\cs \overline{\CP^2}$ with trivial tubular neighborhood and exterior\begin{equation*}(\ast\CP^2\cs \overline{\CP^2})\setminus \nu(S) = \ast\Sigma'_p\setminus \nu(\ast\alpha'_p),\end{equation*}where $\ast \Sigma_p'$ is a $\Q$-homology 4-sphere with non-trivial second Stiefel-Whitney class, Kirby-Siebenmann invariant $\Ks(\ast \Sigma'_p) = 1$, and finite cyclic fundamental group $\pi_1(\ast\Sigma'_p) = \Z/|p|\Z$ generated by the loop $\ast\alpha_p'\subset \ast \Sigma_p'$.\end{proposition}

The proof of Proposition \ref{Proposition Spheres in KS} is similar to the proof of Proposition \ref{Proposition Spheres in S2xS2}.

\subsection{Homeomorphism of pairs}\label{Section Homeomorphism of Pairs}Let $\Sigma_p(S)$ denote the $|p|$-fold branched cover with branch locus $S\subset X$ a locally flat embedded simple 2-sphere in the closed oriented topological simply-connected 4-manifold $X$. The locally flat simple 2-sphere $S\subset X$ lifts to a locally flat embedded simple 2-sphere $\widetilde{S}\subset \Sigma_p(S)$ whose homology class $[\widetilde{S}]\in H_2(\Sigma_p(S))$ is primitive. If the 2-knot group is cyclic, then $H_2(\Sigma_p(S))$ is a free $\Z[\Z/|p|\Z]$-module \cite[Theorem 3.4]{[LeeWilczynski1]}. The hermitian equivariant intersection form\begin{equation}\lambda_{\Sigma_p(S)}: H_2(\Sigma_p(S))\times H_2(\Sigma_p(S))\rightarrow \Z[\Z/|p|\Z]\end{equation}is the nonsingular pairing given by\begin{equation}(x, y)\mapsto \overset{p - 1}{\underset{i = 0}\sum} Q_{\Sigma_p(S)}(x, T^i y) T^{-i}\end{equation}keeps track of the $\Z/|p|\Z = \langle T : T^{|p|} = 1\rangle$-action on $X$ as the deck transformations; see \cite{[LeeWilczynski1], [LeeWilczynski2]} for further details.

\begin{theorem}\label{Theorem LW}Lee-Wilczy\'nski \cite{[LeeWilczynski1], [LeeWilczynski2]}. Let $X$ be a closed oriented topological simply-connected 4-manifold and let $S_0, S_1\subset X$ be locally flat embedded simple 2-spheres that represent a homology class $[S_0] = [S_1]\in H_2(X)$ of divisibility $p\neq 0$. There is a homeomorphism of pairs\begin{equation*}(X, S_0)\rightarrow (X, S_1)\end{equation*}if and only if there is a pointed isometry\begin{equation}\label{Pointed Isometry}(\lambda_{\Sigma_p(S_0)}, [\widetilde{S}_0])\rightarrow (\lambda_{\Sigma_p(S_1)}, [\widetilde{S}_1])\end{equation}of the equivariant intersection forms of the corresponding branched covers that takes $[\widetilde{S}_0]$ to $[\widetilde{S}_1]$.\end{theorem}

Conway-Kasprowski recently proved a result that recovers Theorem \ref{Theorem LW} in \cite{[ConwayKasprowski]}. We now use the observation described after (\ref{Sphere Surgery}) along with Hambleton-Kreck's classification of closed oriented topological 4-manifolds with finite cyclic fundamental group up to homeomorphism \cite[Theorem C]{[HambletonKreck3]} to obtain the following criteria to determine the equivalence class of a locally flat simple 2-sphere of Euler number zero.

\begin{proposition}\label{Proposition Criteria}Let $X$ be a closed oriented topological simply-connected 4-manifold that satisfies either\begin{equation}\label{Hypothesis 1}\sigma(X) = 0,\end{equation}\begin{equation}\label{Hypothesis 2}b_2(X) - |\sigma(X)|\geq 3\end{equation}or\begin{equation}\label{Hypothesis 3}b_2(X)\leq 9.\end{equation}Let $S_0, S_1\subset X$ be a pair of locally flat embedded simple 2-spheres with Euler number $[S_0]^2 = 0 = [S_1]^2$ such that their homology class $[S_0] = [S_1]\in H_2(X)$ is of divisibility $p = 0 \mod 2$ for $p\neq 0$. Then, there is a homeomorphism of pairs\begin{equation}\label{Homeomorphism Pairs Conclusion}(X, S_0)\rightarrow (X, S_1).\end{equation}\end{proposition}

Recall that the $w_2$-type of a closed oriented topological 4-manifold $M$ is\begin{itemize}
\item type (I) if the second Stiefel-Whitney class of the universal cover $\widetilde{M}$ is $w_2(\widetilde{M})\neq 0$,
\item type (II) if $w_2(M) = 0$ or
\item type (III) if $w_2(M)\neq 0$ and $w_2(\widetilde{M}) = 0$.
\end{itemize}

\begin{proof}Construct the closed topological 4-manifolds\begin{center} $Y = (X\setminus \overset{\circ}{\nu}(S_0))\cup (S^1\times D^3)$ and $Y' = (X\setminus \overset{\circ}{\nu}(S_1))\cup (S^1\times D^3)$\end{center}following the assemblage (\ref{Sphere Surgery}). The assumption on the divisibility of the homology class of the simple 2-spheres implies that $\pi_1(Y) \cong \Z/|p|\Z \cong \pi_1(Y')$ by the Seifert-van Kampen theorem. We will see that there is a homeomorphism $Y\rightarrow Y'$ using the following classification result due to Hambleton-Kreck \cite[Theorem C]{[HambletonKreck3]}; see \cite[Section 12.6]{[FNOP]}.

\begin{theorem}\label{Theorem HK}Hambleton-Kreck \cite{[HambletonKreck1], [HambletonKreck3]}. A closed oriented topological 4-manifold with finite cyclic fundamental group is determined up to homeomorphism by its fundamental group, its intersection form over $\Z$, its $w_2$-type and its Kirby-Siebenmann invariant.\end{theorem}

We check that the topological invariants of $Y$ and $Y'$ listed in Theorem \ref{Theorem HK} coincide. The assumption on the simple 2-spheres being homologous implies that they are both ordinary/characteristic and, hence, $Y$ and $Y'$ have the same $w_2$-type by an argument due to Lee-Wilczy\'nski \cite[Proof of Lemma 2.1]{[LeeWilczynski2]}. Lemma \ref{Lemma Properties Belt} reveals that the Euler characteristics satisfy\begin{equation}\label{Euler}\chi(Y) = \chi(X) - 2 = \chi(Y').\end{equation}The existence of a cobordism $(V; Y, Y')$ implies that their Kirby-Siebenmann invariants satisfy\begin{equation*}\Ks(Y) = \Ks(X) = \Ks(Y')\end{equation*}by \cite[Theorem 9.2 (6)]{[FNOP]} and their signatures\begin{equation}\label{Sigma}\sigma(Y) = \sigma(X) = \sigma(Y')\end{equation}by \cite[\S 9.1]{[GompfStipsicz]}. The hypothesis on the Euler number of $S_0$ and $S_1$ forces the intersection form of $X$ to be indefinite. We now argue that the hypothesis (\ref{Hypothesis 1}), (\ref{Hypothesis 2}) and (\ref{Hypothesis 3}) allow us to pin down the isomorphism class of the intersection forms of $Y$ and $Y'$. If $\sigma(X) = 0$ or $b_2(X) - |\sigma(X)|\geq 3$ holds, then both $Q_Y$ and $Q_{Y'}$ are either indefinite forms or zero in the sense that $b_2(Y) = 0 = b_2(Y')$. The latter case is settled by Proposition \ref{Proposition QHSpheres}. Since $Y$ and $Y'$ have the same $w_2$-type, their intersection forms  have the same parity. Given that any two indefinite forms are equivalent if and only if they have the same rank, signature and parity \cite[Theorem 1.2.14]{[GompfStipsicz]}, the identities (\ref{Euler}) and (\ref{Sigma}) imply that $Q_Y$ is equivalent to $Q_{Y'}$. Suppose now that the equality $b_2(X)\leq 9$ of Hypothesis (\ref{Hypothesis 3}) holds and that the intersection forms  $Q_Y$ and $Q_{Y'}$ are definite. It follows from (\ref{Euler}) that  $b_2(Y) = b_2(Y')\leq 7$. Given that any two definite forms of rank at most seven are equivalent if and only if they have the same rank and the same signature \cite{[HM]}, it follows that $Q_Y$ is equivalent to $Q_{Y'}$ also in this case. Theorem \ref{Theorem HK} provides us with a homeomorphism of pairs\begin{equation}(Y, \alpha_Y)\rightarrow (Y', \alpha_{Y'}),\end{equation}where the homotopy class of the simple loops $\alpha_Y\subset Y$ and $\alpha_{Y'}\subset Y'$ generate the respective fundamental group. Without loss of generality, we can rephrase this as a homeomorphism of pairs\begin{equation}\label{Homeomorphism Y}h:(Y, \alpha_Y)\rightarrow (Y, h(\alpha_{Y})).\end{equation}where the homotopy classes of the simple loops $\alpha_Y\subset Y$ and $h(\alpha_{Y})\subset Y'$ generate the respective fundamental group. If the homotopy classes of two simple loops in a 4-manifold are conjugate, then the loops are isotopic \cite[Example 4.1.3]{[GompfStipsicz]}. The induced isomorphism $h_\ast:\pi_1(Y)\rightarrow \pi_1(Y)$ maps the conjugacy class of $[\alpha_Y]$ to the conjugacy class of $[h(\alpha_Y)]$, and these loops correspond to the meridians of the 2-spheres. This implies that there is a homeomorphism\begin{equation}\label{Homeomorphism Exteriors}X\setminus \overset{\circ}{\nu}(S_0)\rightarrow X\setminus \overset{\circ}{\nu}(S_1);\end{equation}see \cite[Section 14.7]{[Hillman]}. Hence, there are at most two such locally embedded simple 2-spheres up to equivalence \cite{[CappellShaneson], [Gordon]}, and they are related by a Gluck twist \cite{[Gluck]}, \cite[p. 156]{[GompfStipsicz]}.

Let $\widetilde{X\setminus \overset{\circ}{\nu}(S_i)}$ be the universal cover of the exterior $X\setminus \overset{\circ}{\nu}(S_i)$. Build the $|p|$-fold branched covers\begin{center}$B_p(S_0)\rightarrow X$ and $B_p(S_1)\rightarrow X$\end{center}of $X$ along $S_0$ and $S_1$, respectively, as\begin{equation}\label{Branched Cover}B_p(S_i) = (\widetilde{X\setminus \overset{\circ}{\nu}(S_i)})\cup_{p\circ\epsilon}(D^2\times S^2).\end{equation}The gluing homeomorphism $p\circ\epsilon$ used in (\ref{Branched Cover}) to identify the common boundaries is the composition of $|p|$ times $\epsilon$ \cite[Section 6.3]{[GompfStipsicz]}, and its isotopy class is determined by the parity of $p$ \cite{[Gluck]}. The hypothesis $p = 0 \mod 2$ implies that the gluing homeomorphism is isotopic to the identity. Given the homeomorphism (\ref{Homeomorphism Exteriors}), we obtain an equivariant homeomorphism $B_p(S_0)\rightarrow B_p(S_1)$ of the branched covers (\ref{Branched Cover}). Theorem \ref{Theorem LWHK} provides us with the homeomorphism of pairs (\ref{Homeomorphism Pairs Conclusion}).\end{proof}

We now apply Proposition \ref{Proposition Criteria} to the cases where the ambient 4-manifold has $b_2(X) = 2$ and indefinite intersection form.

\begin{lemma}\label{Lemma Equivalence Even}If $S_0, S_1\subset S^2\times S^2$ are locally flat embedded simple 2-spheres whose homology class $[S_0] = [S_1]\in H_2(S^2\times S^2)$ is of divisibility $|p|\geq 2$, then there is a homeomorphism of pairs\begin{equation}\label{Homeomorphism Pairs Proposition S2xS2}h:(S^2\times S^2, S_0)\rightarrow (S^2\times S^2, S_1).\end{equation}Furthermore, the homeomorphism (\ref{Homeomorphism Pairs Proposition S2xS2}) can be taken to induce the identity map on $H_2(S^2\times S^2)$.\end{lemma}

\begin{proof}Corollary \ref{Corollary Classes S2xS2} lists the homology classes that must be considered. The corresponding locally flat simple 2-spheres were constructed in Proposition \ref{Proposition Spheres in S2xS2}. If $p = 0\mod 2$, the existence of (\ref{Homeomorphism Pairs Proposition S2xS2}) follows from Proposition \ref{Proposition Criteria}. The case $p \neq 0 \mod 2$ up to equivalence was established by Sato \cite[Theorem 2.1]{[Sato4]}, and we present an alternative (yet similar) argument. The proof of Proposition \ref{Proposition Criteria} does not use the hypothesis on the parity of the divisibility up to the existence of the homeomorphism of the exteriors (\ref{Homeomorphism Exteriors}). Hence, there are at most two such locally flat simple 2-spheres that are related by a Gluck twist. However, Lemma \ref{Lemma QHSpheres} states that one of these simple 2-spheres is locally flat embedded in $\CP^2\#\overline{\CP^2}$ and not in $S^2\times S^2$. It follows that the homeomorphism of pairs (\ref{Homeomorphism Pairs Proposition S2xS2}) exists regardless of the parity of $p$. To see that such homeomorphism can be taken to induce the identity map on $H_2(S^2\times S^2)$, one can use a well-documented argument that we now outline. Since the induced isomorphism on $H_2(S^2\times S^2)$ satisfies $h_\ast([S_0]) = \pm [S_1]$, it follows that\begin{equation}\label{Induced S2xS2}h_\ast = \pm\begin{pmatrix}
1 & 0 \\
0 & 1 
\end{pmatrix};\end{equation}see (\ref{Automorphisms S2xS2}) for a description of the automorphism group. If $h_\ast = \begin{pmatrix}
- 1 & 0 \\
0 & -1 
\end{pmatrix}$, the homeomorphism $h|_{S_0}$ is orientation-reversing. In this case, we employ a well-documented argument due to Sato \cite[Proof of Theorem 2.4]{[Sato2]} (cf. \cite[Proof of Corollary 2]{[Sato1]}) to see that there is homeomorphism $\psi:S^2\times S^2\rightarrow S^2\times S^2$ such that the induced isomorphism $(\psi\circ h)_\ast$ is the identity map on $H_2(S^2\times S^2)$; cf. \cite[Proof of Theorem 4.8]{[ConwayOrson]}. Let $-S_1$ be $S_1$ with the opposite orientation and decompose $(S^2\times S^2, \pm S_1) = (\Sigma_p\setminus \overset{\circ}{\nu}(\alpha_p)\cup (D^2\times S^2), \nu(S^2))$, where $\Sigma_p\setminus \overset{\circ}[\nu](\alpha_p)$ is the complement of the simple loop in the corresponding $\Q$-homology 4-sphere $\Sigma_p$. The induced map $h_\ast$ yields a composition of group isomorphisms\begin{equation}\label{Sign Change}H_2(\nu(S^2))\rightarrow H_2(D^2\times S^2))\overset{G_\ast}{\rightarrow} H_2(D^2\times S^2)\rightarrow H_2(\nu(S^2))\end{equation}that is multiplication by -1. As Sato describes, we can choose a homeomorphism $G':D^2\times S^2\rightarrow D^2\times S^2$ to produce the self-homeomorphism $\psi$ to flip the overall sign in the composition (\ref{Sign Change}). This guarantees that the composition $\psi\circ h$ induces the identity map on $H_2(S^2\times S^2)$.\end{proof}

\begin{lemma}\label{Lemma Equivalence Even Twisted}Let $X$ be either $\CP^2\#\overline{\CP^2}$ or $\ast\CP^2\#\overline{\CP^2}$. If $S_0, S_1\subset X$ are locally flat embedded simple 2-spheres whose homology class $[S_0] = [S_1]\in H_2(X)$ is of divisibility $|p|\geq 2$ and self-intersection zero, then there is a homeomorphism of pairs\begin{equation}\label{Homeomorphism Pairs Proposition Twisted}h:(X, S_0)\rightarrow (X, S_1).\end{equation}Furthermore, the homeomorphism (\ref{Homeomorphism Pairs Proposition Twisted}) can be taken to induce the identity map on $H_2(X)$.\end{lemma}

\begin{proof}The proof is similar to the one of Lemma \ref{Lemma Equivalence Even}. The list of homology classes that have to be considered are given in Corollary \ref{Corollary Classes Twisted} and Corollary \ref{Corollary Classes KS}. For both of these ambient 4-manifolds, these second homology classes are of the form\begin{equation*}a\cdot x + b\cdot y\end{equation*}for $|a| = |p| = |b|$ and the simple 2-spheres were constructed in Proposition \ref{Proposition Spheres in Twisted} and Proposition \ref{Proposition Spheres in KS}; see Remark \ref{Remark Construction Sato 2}. For $X = \ast\CP^2\#\overline{\CP^2}$, the lemma follows from Proposition \ref{Proposition Criteria}, which also covers the cases with $p = 0 \mod 2$ for $X = \CP^2\#\overline{\CP^2}$. The case $p \neq 0 \mod 2$ is covered by the argument used in the proof of Lemma \ref{Lemma Equivalence Even}. Thus, the homeomorphism of pairs (\ref{Homeomorphism Pairs Proposition Twisted} exists. If $h_\ast([S_0]) = - [S_1]$ were to hold, we can use a self-homeomorphism $\psi: \CP^2\cs \overline{\CP^2}\rightarrow \CP^2\cs \overline{\CP^2}$ so that the composition $\psi\circ h: (\CP^2\cs\overline{\CP^2}, S_0)\rightarrow (\CP^2\cs\overline{\CP^2}, S_1)$ does induce the identity on $H_2(\CP^2\cs\overline{\CP^2})$ using a modification of Sato's argument presented in the proof of Lemma \ref{Lemma Equivalence Even}; cf. Remark \ref{Remark Construction Sato 2}. Explicit generators of the automorphism group  $\Aut(\Z^2, \langle 1\rangle \oplus \langle -1\rangle)$ were given by Wall \cite{[Wall]}. Any such automorphism is realized by a self-homeomorphism \cite[Theorem 1.5, Addendum]{[Freedman]}.\end{proof}

\begin{remark}The homology classes $(\pm 2, 0)$ and $(0, \pm 2)\in H_2(X) = \Z\times \Z$ are yet to be addressed in order to extend Theorem \ref{Theorem A} and Theorem \ref{Theorem B} to the ambient 4-manifolds with vanishing signature $\CP^2\cs\overline{\CP^2}$ or $\ast\CP^2\cs\overline{\CP^2}$.\end{remark}

\section{Proofs}\label{Section Proofs}

\subsection{Proof of Theorem \ref{Theorem A}.}\label{Section Proof of Theorem A}
Throughout this section, we denote by $x = [S^2\times \{pt\}]$ and $y = [\{pt\}\times S^2]$ the standard generators of the group $H_2(S^2\times S^2) = \Z\times \Z$. Theorem \ref{Theorem A} follows from the next theorem.

\begin{theorem}\label{Theorem Product}A homology class $\alpha = a\cdot x+b\cdot y\in H_2(S^2\times S^2)$ of divisibility $|p| \geq  2$ is represented by a locally flat embedded simple 2-sphere in $S^2\times S^2$ if and only if either\begin{enumerate}
\item $a = p$ and $b = 0$ or
\item $a = 0$ and $b = p$.\end{enumerate}In each of these cases, there is a unique locally flat simple 2-sphere up to ambient isotopy.\end{theorem}

\begin{proof}Corollary \ref{Corollary Classes S2xS2} establishes the existence claims. The corresponding locally flat simple 2-spheres and their exteriors are constructed in Proposition \ref{Proposition Spheres in S2xS2} using the surgical procedure of Section \ref{Section Surgery}. The simple 2-spheres are equivalent by Lemma \ref{Lemma Equivalence Even} and the homeomorphism of pairs induces the identity map on $H_2(S^2\times S^2)$. Results of Perron \cite{[Perron]} and Quinn \cite[Theorem 1.1]{[Quinn2]} imply that they are ambiently isotopic; cf. \cite[Proof of Corollary 2]{[Sato1]}.\end{proof}

\subsection{Proof of Theorem \ref{Theorem B}.}\label{Section Proof of Theorem B}Lee-Wilczy\'nski covered all cases in \cite[Addendum 1 (3)]{[LeeWilczynski2]} except for ordinary homology classes $x_0 = x/p$ of self-intersection $x_0\cdot x_0 = 0$ in an ambient 4-manifold $X$ that satisfies $b_2(X) = |\sigma(X)| + 2 = 5$ or 6 and divisibility $p = 0 \mod 2$. Under the extra hypothesis  $\sigma(X)\neq 0$ of Theorem \ref{Theorem B}, the existence of a homeomorphism of pairs\begin{equation}\label{Homeomorphism Theorem B}h: (X, S_0)\rightarrow (X, S_1)\end{equation}in all of these cases follows from Proposition \ref{Proposition Criteria}. We now argue that if the induced map $h_\ast:H_2(X)\rightarrow H_2(X)$ itself is not the identity map, then (\ref{Homeomorphism Theorem B}) can be composed with a homeomorphism $\psi: X\rightarrow X$ such that $(\psi\circ h)_\ast:H_2(X)\rightarrow H_2(X)$ is the identity map. Representatives of the homeomorphism classes of $X$ are\begin{center}$(S^2\times S^2)\cs N_k$, $(S^2\times S^2)\cs \ast N_k$, $(S^2\times S^2)\cs \overline{N}_k$ and $(S^2\times S^2)\cs \ast\overline{N}_k$\end{center}for $N_k = k\CP^2$ and $\ast N_k = \ast\CP^2\cs (k - 1)\CP^2$ for $k\in \{3, 4\}$ by the classification of closed oriented topological simply-connected 4-manifolds of Freedman \cite[Theorem 1.5]{[Freedman], [FreedmanQuinn]}; \cite[Theorem 1.2.26]{[GompfStipsicz]}. Without loss of generality, we can assume that $S_i\subset S^2\times S^2\setminus D^4\subset X$. Indeed, Theorem \ref{Theorem HK} implies that surgery on the locally flat embedded 2-sphere $S_i\subset X$ as in (\ref{Sphere Surgery}) results in a closed oriented topological 4-manifold $Y$ with finite cyclic fundamental group homeomorphic to\begin{center}$\Sigma_p\cs N_k$, $\Sigma_p\cs \ast N_k$, $\Sigma_p\cs \overline{N}_k$ and $\Sigma_p\cs \ast\overline{N}_k$\end{center}(depending on the initial choice of $X$), where $\Sigma_p$ is a $\Q$-homology 4-sphere; see Section \ref{Section Auxiliary Manifolds}. Explicit generators for the automorphism group $\Aut(H_2(X), Q_X)$ are given in \cite{[Wall]}, and any automorphism of the intersection form $Q_X$ can be realized by a self-homeomorphism of $X$ by \cite[Theorem 1.5, Addendum]{[Freedman]}. This self-homeomorphism can then be composed with the homeomorphism used in the proof of Lemma \ref{Lemma Equivalence Even} (based on Sato's argument \cite{[Sato1]}) to conclude that $\psi: X\rightarrow X$ exists and $(\psi\circ h)_\ast: H_2(X)\rightarrow H_2(X)$ is the identity map. The existence of an ambient isotopy follows from the results of Perron \cite{[Perron]} and Quinn \cite{[Quinn2]}.\hfill $\square$ 






\begin{thebibliography}{99}
\bibitem{[Akbulut]} S. Akbulut, \emph{Scharlemann's manifold is standard}, Ann. of Math. 149 (1999), 497 - 510.


\bibitem{[Boyer]} S. Boyer, \emph{Realization of simply-connected 4-manifolds with a given boundary}, Comment. Math. Helv. 68 (1993), 20 - 47.

\bibitem{[CappellShaneson]} S. E. Cappell and J. L. Shaneson, \emph{There exist equivalent knots with the same complement}, Ann. of Math. 103 (1979), 349 - 353.


\bibitem{[Conway2]} A. Conway, \emph{On classifying knotted surfaces}, arXiv:2611.16124, 2026.

\bibitem{[ConwayKasprowski]} A. Conway and D. Kasprowski, \emph{Homeomorphisms of surfaces in 4-manifolds}, arXiv:2609.01545v1.

\bibitem{[ConwayOrson]} A. Conway and P. Orson, \emph{Locally flat simple spheres in $\mathbb{C} P^2$}, Bull. London Math. Soc. 57 (2025), 150 . 163.

\bibitem{[Freedman]} M. H. Freedman, \emph{The topology of four-dimensional manifolds}, J. Differential Geom. 17 (1982), 357 - 453.

\bibitem{[FreedmanQuinn]} M. H. Freedman and F. Quinn,  \emph{Topology of 4-manifolds}, Princeton Math. Series 39, Princeton University press, Princeton, NJ, 1990.



\bibitem{[FNOP]} S. Friedl, M. Nagel, P. Orson and M. Powell, \emph{The foundations of four-manifold theory in the topological category}, New York Journal of Math. Monographs, Vol. 6, 2025.  https://nyjm.albany.edu/m/2025/6.htm




\bibitem{[Gluck]} H. Gluck, \emph{The embedding of two-spheres in the four-sphere}, Trans. Amer. Math. Soc. 104 (1962),  308 - 333.

\bibitem{[GompfStipsicz]} R. E. Gompf and A. I. Stipsicz, \emph{4-Manifolds and Kirby Calculus}, Graduate Studies in Mathematics, 20. Amer. Math. Soc., Providence, RI, 1999. xv + 557 pp.

\bibitem{[Gordon]} C. McA. Gordon, \emph{Knots in the 4-sphere}, Comm. Math. Helv. 51 (1976), 585 - 596.


\bibitem{[HambletonKreck1]} I. Hambleton and M. Kreck, \emph{On the classification of topological 4-manifolds with finite fundamental group}, Math. Ann. 280 (1988), 85–104

\bibitem{[HambletonKreck2]} I. Hambleton and M. Kreck, \emph{Cancellation of hyperbolic forms and topological four-manifolds}, J. Reine Angew. Math. 443 (1993), 21 – 47.

\bibitem{[HambletonKreck3]} I. Hambleton and M. Kreck, \emph{Cancellation, elliptic surfaces and the topology of certain four-manifolds}, J. Reine Angew. Math. 444 (1993), 79 – 100.


\bibitem{[Hillman]} J. Hillman, \emph{Four-manifolds, geometries and knots}, Geom. Topol. Monographs Vol 5 (2002)

\bibitem{[HM]} D. H\"usemoller and J. Milnor, \emph{Symmetric bilinear forms}, Ergebnisse der Mathematik und ihrer Grenzgebiete, Band 73, Springer-Verlag, New York, 1973.

\bibitem{[KervaireMilnor]} M. A. Kervaire and J. Milnor, \emph{On 2-spheres in 4-manifolds}, 47 (1961), 1651 - 1657.





\bibitem{[LP]} F. Laudenbach and V. Po\'enaru, \emph{A note on 4-dimensional handlebodies}, Bull. Soc. Math. France 100 (1972), 337 - 344.

\bibitem{[LeeWilczynski1]} R. Lee and D. M. Wilczy\'nski, \emph{Locally flat 2-spheres in simply connected 4-manifolds}, Comment. Math. Helv. 65 (1990), no. 3, 388–412.

\bibitem{[LeeWilczynski2]} R. Lee and D. M. Wilczy\'nski, \emph{Representing homology classes by locally flat 2-spheres}, K-Theory 7 (1993), no. 4, 333–367.




\bibitem{[Pao]} P. S. Pao, \emph{The topological structure of 4-manifolds with effective torus actions I}, Trans. Amer. Math. Soc. 18 (1943), 12 - 20.

\bibitem{[Perron]} B. Perron, \emph{Pseudo-isotopies et isotopies en dimension quatre dans la cat\'egorie topologique}, Topology 25 (1986), 381 - 397.



\bibitem{[Quinn2]} F. Quinn, \emph{Isotopy of 4-manifolds}, J. Differential Geom. 24 (1986), 381 - 397.

\bibitem{[Sato1]} Y. Sato, \emph{Smooth 2-knots in $S^2\times S^2$ with simply connected complements are topologically unique}, Proc. Amer. Math. Soc. 105 (1989), 479 - 485.

\bibitem{[Sato2]} Y. Sato, \emph{Locally flat 2-knots in $S^2\times S^2$ with the same fundamental group}, Trans. Amer. Math. Soc. 323 (1991), 911 - 920.

\bibitem{[Sato3]} Y. Sato, \emph{2-knots in $S^2\times S^2$ and homology 4-spheres}, Osaka J. Math.28 (1991), 243 - 253.

\bibitem{[Sato4]} Y. Sato, \emph{The reflexivity of 2-knots in $S^2\times S^2$}, J. Knot Theory and Its Ram 1 (1992), 21 - 29.




\bibitem{[Torres]} R. Torres, \emph{Topologically isotopic and smoothly inequivalent 2-spheres in simply connected 4-manifolds whose complement has a prescribed fundamental group}, Alg. Geom. Top. 24 (2024), 2351 - 2365.

\bibitem{[Tristam]} A. G. Tristam, \emph{Some cobordism invariants for links}, Proc. Camb. Phil. Soc. 66 (1969), 251 - 264.



\bibitem{[Wall]} C. T. C. Wall, \emph{On the orthogonal groups of unimodular quadratic forms. II}, J. Reine Angew. Math. 213 (1963), 122 - 136.

\end{thebibliography}
\end{document}